\documentclass[12pt]{amsart}
\usepackage[english]{babel}
\usepackage[letterpaper,top=3cm,bottom=3cm,left=3.25cm,right=3.25cm,marginparwidth=1.75cm]{geometry}
\usepackage{amsmath}
\numberwithin{equation}{section}
\usepackage{amsthm,amssymb,mathtools}
\usepackage{graphicx}
\usepackage{float}
\floatstyle{plaintop}
\newfloat{algorithm}{htbp}{loa}
\floatname{algorithm}{Algorithm}
\usepackage{caption}
\usepackage{booktabs,enumitem,placeins,needspace,xurl}
\usepackage[colorlinks=true,linkcolor=blue,citecolor=green,urlcolor=green]{hyperref}
\newtheorem{theoremp}{Theorem}[section]
\newenvironment{theorem}{\vspace{5pt}\begin{theoremp}}{\end{theoremp}\vspace{5pt}}
\newtheorem{propositionp}[theoremp]{Proposition}
\newenvironment{proposition}{\vspace{5pt}\begin{propositionp}}{\end{propositionp}\vspace{5pt}}
\newtheorem{corollaryp}{Corollary}[section]
\newenvironment{corollary}{\vspace{5pt}\begin{corollaryp}}{\end{corollaryp}\vspace{5pt}}
\newtheorem{lemmap}[theoremp]{Lemma}
\newenvironment{lemma}{\vspace{5pt}\begin{lemmap}}{\end{lemmap}\vspace{5pt}}

\newtheoremstyle{boldremark}%
  {5pt}%
  {5pt}%
  {\normalfont}%
  {}%
  {\bfseries}%
  {.}%
  { }%
  {}%
\theoremstyle{boldremark}
\newtheorem{remark}{Remark}[section]
\newtheorem{assumption}{Assumption}[section]

\makeatletter
\def\@adminfootnotes{%
  \let\@makefnmark\relax \let\@thefnmark\relax
  \ifx\@empty\@date\else \@footnotetext{\@setdate}\fi
  \ifx\@empty\thankses\else \@footnotetext{%
    \def\par{\let\par\@par}\@setthanks}%
  \fi
  \ifx\@empty\@subjclass\else \@footnotetext{\@setsubjclass}\fi
  \ifx\@empty\@keywords\else \@footnotetext{\@setkeywords}\fi
}
\makeatother

\DeclareMathOperator*{\argmin}{arg\,min}
\DeclareMathOperator{\spanop}{span}
\newcommand{\R}{\mathbb{R}}
\newcommand{\MN}{\mathcal M_P}
\newcommand{\CN}{\mathcal C_P}

\newcommand{\doi}[1]{\url{https://doi.org/#1}}

\title[Adaptive Gaussian approximation]{Adaptive Gaussian approximation of elliptic problems}
\author[D. Fern\'andez]{Daniel Fern\'andez\textsuperscript{$\ast$}}
\author[E. Zuazua]{Enrique Zuazua\textsuperscript{$\ast,\dagger,\ddagger$}}
\thanks{\textsuperscript{$\ast$}Chair for Dynamics, Control, Machine Learning, and Numerics (Alexander von Humboldt Professorship), Department of Mathematics, Friedrich-Alexander-Universit\"at Erlangen-N\"urnberg, 91058 Erlangen, Germany.\newline
\emph{Emails:} \texttt{daniel.fernandez@fau.de}, \texttt{enrique.zuazua@fau.de}.}
\thanks{\textsuperscript{$\dagger$}Chair of Computational Mathematics, Fundaci\'on Deusto, 48007 Bilbao, Spain.}
\thanks{\textsuperscript{$\ddagger$}Departamento de Matem\'aticas, Universidad Aut\'onoma de Madrid, 28049 Madrid, Spain.}
\subjclass[2020]{41A30, 49J45, 41A50, 65D15, 65K10, 65N99, 68T07}
\keywords{Gaussian translates, nonlinear approximation, variational attainment,
metric projection, adaptive projected descent, elliptic energy minimization}
\hypersetup{pdftitle={Adaptive Gaussian approximation of elliptic problems},
  pdfauthor={Daniel Fern\'andez and Enrique Zuazua}}

\begin{document}

\begin{abstract}
In Gaussian-based solvers for elliptic partial differential equations
(PDEs), an upper bound on the energy controls the norm of the
approximate solution. However, the weights are not controlled by the energy, thus they can still grow without bound. For instance, as two
Gaussian centers approach each other, large contributions of opposite
sign can nearly cancel, and their sum can converge to a Gaussian
derivative. In this work, we address this gap by grouping nearby Gaussians
into blocks that preserve their weighted sum and represent its limit
when the centers coincide. Indeed, for a class of
whole-space elliptic energies in any dimension, we prove that minimizing sequences at
fixed scale and budget have subsequences converging strongly to a minimizer
in the completed class. We also develop an adaptive descent method
based on these blocks and prove that it converges to a stationary point. We use a Poisson--Boltzmann-type
problem and its linearization as a testbed for the method. For manufactured solutions
that require collisions, our adaptive descent method can achieve lower
energy-norm errors than direct optimization of the Gaussian weights
and centers.
\end{abstract}

\maketitle

\section{Introduction}\label{sec:introduction}
A variational neural solver~\cite{e-yu} can approximate the
solution of an elliptic equation in the energy norm while its weights grow
without bound. The energy controls the approximation while allowing unbounded
parameter sublevel sets, a \emph{coercivity gap} studied in~\cite{zuazua}.
Which limits can a fixed number of units approach, and how can a solver
represent them?

To study these issues precisely, we use the whole-space
Poisson--Boltzmann-type problem with load $f$,
\begin{equation}\label{eq:elliptic-problem}
 -\Delta u+(1-\lambda)u+\lambda\sinh u=f \quad\text{in }\R^d,
 \qquad f\in H^{-1}(\R^d),\quad \lambda\ge0 .
\end{equation}
At $\lambda=1$ we recover the $\sinh u$ reaction of the nonlinear
Poisson--Boltzmann equation~\cite{chen-holst-xu}, and at $\lambda=0$ its
linearization about $u=0$.
We minimize the corresponding energy over the class of sums of Gaussian translates
{
\[
 \MN=\left\{\sum_{j=1}^{P} w_j G(\cdot-b_j): w_j\in\R,\ b_j\in\R^d\right\},
 \qquad G(x)=\exp\!\left(-\frac{|x|^2}{2\sigma^2}\right).
\]
}
We fix the center budget $P\ge1$ and scale $\sigma>0$ and vary the weights and centers.

Two centers already exhibit the gap. For any unit direction $e$,
their centered difference satisfies
\begin{equation}\label{eq:gaussian-first-derivative}
 v_h=\frac{G(\cdot+he)-G(\cdot-he)}{2h}
 \longrightarrow \partial_eG\qquad\text{in }H^1(\R^d)\text{ as }h\to0 .
\end{equation}
No finite sum of Gaussian translates equals $\partial_eG$. For $\lambda=0$
and $f=(I-\Delta)\partial_eG$, the exact solution is $\partial_eG$, so
\eqref{eq:gaussian-first-derivative} approaches the energy infimum over
pairs without attaining it.
For other examples of nonclosed neural network classes,
see~\cite{mahan,petersen}.

In the basis formed by the average and divided difference of the translates,
the coefficients are the sum of the weights and their difference times
the half-gap. Both stay finite in~\eqref{eq:gaussian-first-derivative}.
At coincidence this basis gives a Gaussian and its directional derivative.
Larger clusters can represent higher derivatives.
Section~\ref{sec:stationarity} gives the normalization used in the algorithm.

\subsection{Main results}\label{sec:main-results}
{
\begin{itemize}
\item \textbf{Completion restores attainment at fixed budget in every dimension.}
Fix the scale and a budget of $P$ centers. In every dimension, the
strong $H^1$-closure of $\MN$ is weakly sequentially
closed. Under standard functional-analytic assumptions, the infimum of the
energy over ordinary translates is attained in the completed class, and every minimizing
sequence has a subsequence converging strongly in $H^1$ to a minimizer
(Theorem~\ref{thm:completed-attainment}). At a collision site $b$, the limiting
contribution has the form $p(\partial)G(\cdot-b)$, where $p$ is a real
polynomial and $p(\partial)=p(\partial_{x_1},\ldots,\partial_{x_d})$
is the corresponding constant-coefficient differential operator. The minimum budget
is the fewest Gaussian centers needed to approximate a given limit
arbitrarily closely in the energy norm. For example, the first derivative
in \eqref{eq:gaussian-first-derivative} needs two centers, even though
they merge at a single point. We determine this minimum explicitly in
two dimensions (Proposition~\ref{thm:planar-budget}), complementing the explicit
count in one dimension~\cite[Theorem~3.2]{fernandez}.

\item \textbf{A small change in the PDE load can split a cluster.}
For an exact solution in the completed Gaussian class on the line, keep its
minimum center budget. A sufficiently small load perturbation in a generic
direction gives a unique minimizer. A coupled criterion determines which
clusters split. Several can split at once, with one center separating from
each (Theorem~\ref{thm:one-center-release}).

\item \textbf{Adaptive projected descent converges to a stationary point.}
After each accepted step, the algorithm merges eligible nearby blocks.
We show that after the last insertion or merge, the block parameters converge.
At the limit, no adjustment within those blocks lowers the energy to first
order (Theorem~\ref{thm:joint-stationarity}).
\end{itemize}
}

{
\subsection{Implications for variational PDE solvers}\label{sec:implications}
The divided difference in \eqref{eq:gaussian-first-derivative} applies
to any unit differentiable in the energy norm. Two units with opposite
output weights can approach any directional derivative in its parameters.
For neurons with common input weight $\omega$ and smooth activation $\psi$,
the divided difference in the bias converges to $\psi'(\omega\cdot x+b)$
in $H^1$ on a bounded domain as both biases approach $b$. Which combinations
of derivatives can a fixed number of units realize in other approximation families,
and which coordinates retain them during descent?\par}

\subsection{Relation to earlier work}\label{sec:related}
\emph{Closure and attainment.}
Completion by parameter derivatives is classical for exponential sums
and $\gamma$-polynomials~\cite{braess,deboor-gamma} and was proposed
for radial basis functions by Girosi and Poggio~\cite{girosi-poggio}.
For translated kernels on the line,
Fern\'andez~\cite[Theorem~3.2, Corollary~3.1, and Section~3.4]{fernandez}
proved the derivative closure and variational attainment and studied the
transfer to derivative blocks. Gaussian centers in higher dimensions can
collide along independent directions.
Kammler~\cite{kammler-multivariate,kammler-unbounded} used the
dimension of a derivative space to define the order of an exponential
sum, and Mourrain~\cite{mourrain} relates it to Hankel rank. We use it
to determine the minimum center budget of a planar field $p(\partial)G$
(Proposition~\ref{thm:planar-budget}). Bivariate ideal interpolation
permits coalescing complex sites
\cite{deboor-ideal,deboor-shekhtman,shekhtman,jiang-interpolation}, and
the perturbation to real sites used in our proof follows from
\cite[Theorem~3]{wang-jiang}. Related attainment results cover shallow
residual ReLU networks~\cite{dereich-jentzen-kassing} and ReLU networks
with one hidden layer~\cite{martinet-bungert}.

\emph{Collisions.}
Kammler~\cite{kammler-ivp} used the coefficients and initial values of
a differential equation to derive first-order conditions for best
exponential approximation when exponents coalesce. Our block
coordinates extend this parametrization to directional restrictions
with shared centers. Batenkov and Yomdin~\cite{batenkov-yomdin} relate
collisions in the Prony system to the coefficients and real roots of
the annihilating polynomial, and Riener and
Schabert~\cite{riener-schabert} bound the number of distinct roots at
extreme points of linear slices of the real-rooted polynomials.
For quadratic energies, Fern\'andez~\cite[Theorem~3.3]{fernandez}
proved robust nonattainment for an open set of targets near a double
site with additional simple sites. Theorem~\ref{thm:one-center-release}
determines which clusters of arbitrary multiplicity split under a
generic load perturbation for both elliptic models.

\emph{Computation.}
Stable Gaussian bases and divided differences also arise in
interpolation~\cite{deboor,schaback-coalescence,fornberg}. The descent
analysis uses the Kurdyka--{\L}ojasiewicz theory
of~\cite{attouch-bolte-svaiter}. Refits of the linear coefficients
are related to variable
projection~\cite{golub-pereyra} and to split-parameter optimization of
elliptic energies~\cite{magueresse-badia}. For Gaussian sampling of point masses
see~\cite{vetterli-marziliano-blu}.

\Needspace{5\baselineskip}

\section{Attainment and the geometry of collisions}\label{sec:main}
\subsection{Setting}\label{sec:model}
Let $H=H^1(\R^d)$ with norm
$\|v\|_H^2=\|v\|_{L^2}^2+
\|\nabla v\|_{L^2}^2$.
The completed Gaussian class is $\CN=\overline{\MN}^{\,H}$. We consider energies of the form
\begin{equation}\label{eq:energy-general}
 J(v)=\tfrac12\|v\|_H^2+\mathcal F(v).
\end{equation}
\begin{assumption}\label{asu:energy}
(A1) $\mathcal F:H\to(-\infty,\infty]$ is convex and lower
semicontinuous. (A2) The restriction of $J$ to $\CN$ is finite
and continuous in the norm of $H$.
\end{assumption}
For \eqref{eq:elliptic-problem} the energy is
\begin{equation}\label{eq:pb_energy}
 J_\lambda(v)=\tfrac12\|v\|_H^2-\langle f,v\rangle+
 \lambda\int_{\R^d} F(v)\,dx,\qquad F(t)=\cosh t-1-\tfrac12t^2 ,
\end{equation}
omitting the integral when $\lambda=0$. Appendix~\ref{app:energy-assumptions}
verifies Assumption~\ref{asu:energy} for $J_\lambda$.
The exact PDE solution $u^\ast$ is the unique minimizer of $J_\lambda$
over $H$. In the linear case it is the
Riesz representative of $f$ and
\[
 J_0(v)-J_0(u^\ast)=\tfrac12\|v-u^\ast\|_H^2 .
\]

\subsection{Attainment and compactness}\label{sec:attainable}
For a real polynomial symbol $p$, let $p(\partial)$ denote its constant-coefficient
differential operator.
\begin{lemma}\label{lem:gaussian-profile-compactness}
A bounded sequence in $\MN$ has a subsequence whose centers can be partitioned
into groups $A$ so that $v_n=\sum_A g_{A,n}(\cdot-c_{A,n})$,
with $g_{A,n}\in\mathcal M_{|A|}$. Distinct reference centers separate to infinity.
Each $c_{A,n}$ converges or escapes, and $g_{A,n}\to g_A\in\mathcal C_{|A|}$
in $H$ and uniformly. Each $g_A$ is a sum of terms $p(\partial)G(\cdot-h)$
at the limiting relative sites $h$. If $c_{A,n}\to c_A$, the weak limit
of $v_n$ is $g_A(\cdot-c_A)$. If all groups escape, it is zero.
\end{lemma}
\begin{proof}
Pass to a subsequence on which all centers and pairwise differences
converge or escape to infinity. Group centers at bounded mutual
distance. Choosing a reference center $c_{A,n}$ in each group gives
\[
 v_n=\sum_A g_{A,n}(\cdot-c_{A,n}),\qquad
 g_{A,n}=\sum_{j\in A}w_{j,n}G\bigl(\cdot-(b_{j,n}-c_{A,n})\bigr).
\]
At each limiting relative site $h$, form the Cartesian grid of the
coordinate values of the centers approaching $h$, passing to a subsequence
with fixed node counts. In coordinate $\ell$, write $G_1(s)=e^{-s^2/(2\sigma^2)}$
and take the divided difference $D_{j,n}$ of $a\mapsto G_1(\cdot-a)$ at the
first $j+1$ nodes. The Hermite--Genocchi formula~\cite{deboor} gives
\[
 j!\,D_{j,n}\longrightarrow(-1)^j G_1^{(j)}(\cdot-h_\ell)
 \qquad\text{in }H^1(\R)\text{ and uniformly.}
\]
Since $G$ factors by coordinate, products of these differences give a
grid basis converging in both norms to distinct Gaussian derivatives at $h$.

To bound the coefficients of all groups at once, translate the bases back by
their respective $c_{A,n}$ and form their joint $H$-Gram matrix $M_n$.
Within a group the limiting basis is independent,
as division by $\widehat G$ reduces it to point-mass derivatives at distinct sites.
Between groups the entries vanish in the limit by separation and the
Riemann--Lebesgue lemma. Thus $M_n$ has a positive-definite limit, and
the coefficient vector $a_n$ of $v_n$ satisfies, for all large $n$,
\[
 c|a_n|^2\le a_n^\top M_n a_n=\|v_n\|_H^2,\qquad c>0.
\]
This bound gives a convergent subsequence of $a_n$, along which each $g_{A,n}$ converges in
both norms to a member of $\mathcal C_{|A|}$. Translating back gives
weak limit zero for every escaping group, and at most one group stays bounded.
\end{proof}

\begin{theorem}[Attainment and compactness]\label{thm:completed-attainment}
In every dimension, $\CN$ is weakly sequentially closed in $H$.
Under Assumption~\ref{asu:energy}, $\inf_{v\in\MN}J(v)=\min_{v\in\CN}J(v)$.
For every minimizing sequence in either class, the $H$-distance to the
set of minimizers in $\CN$ tends to zero, and each subsequence has a further
subsequence converging strongly to a minimizer. If the minimizer is
unique or the sequence has a weak limit, the entire sequence converges strongly.
\end{theorem}

\begin{proof}
\emph{Weak closure.} Given $z_n\in\CN$ with $z_n\rightharpoonup z$,
choose $v_n\in\MN$ with $\|v_n-z_n\|_H\le1/n$. Then
$v_n\rightharpoonup z$, and Lemma~\ref{lem:gaussian-profile-compactness} places
$z$ in $\CN$ as zero or the translated limit of the bounded group.

\emph{Attainment.} Since $J(0)$ is finite by (A2), (A1) gives $\mathcal F$
a continuous affine lower bound. The quadratic term then makes $J$ coercive.
A minimizing sequence in $\CN$ has a weakly convergent subsequence whose
limit minimizes $J$ by weak closure and lower semicontinuity. Density of
$\MN$ and (A2) give equality of the infima.

\emph{Strong convergence.} Every subsequence of a minimizing sequence
$(v_n)$ has a further subsequence converging weakly to a minimizer $z$.
Along this subsequence $J(v_n)\to J(z)$, so weak lower semicontinuity of
$\mathcal F$ gives
\[
 \limsup_n\tfrac12\|v_n\|_H^2
 =J(z)-\liminf_n\mathcal F(v_n)
 \le J(z)-\mathcal F(z)=\tfrac12\|z\|_H^2 .
\]
Weak convergence gives the reverse bound on the limit inferior, hence
strong convergence. This subsequence argument gives convergence in distance
to the minimizer set, and convergence to $z$ whenever all weak limits coincide.
\end{proof}

\begin{remark}[Equivalent energy norms]\label{rem:extensions}
Every function in $H$ has a nearest point in $\CN$. The proof also permits
$\tfrac12 a(v,v)$ as the quadratic term in \eqref{eq:energy-general}
for any bounded symmetric coercive bilinear form $a$ on $H$, since
its norm is equivalent to $\|\cdot\|_H$.
\end{remark}

\subsection{Derivative limits and minimum center budgets}\label{sec:derivative-form}
Let $\partial^\ast p$ denote the span of $p$ and all its partial derivatives.
\begin{proposition}[Derivative representation]\label{thm:general-derivative-closure}
Each nonzero $v\in\CN$ is uniquely represented, up to reordering, as
$\sum_{q=1}^Q p_q(\partial)G(\cdot-b_q)$ with distinct sites $b_q$ and
nonzero real symbols $p_q$. They satisfy
$\sum_q\dim\partial^\ast p_q\le P$ and
$\deg p_q+1\le\dim\partial^\ast p_q$.
\end{proposition}
\begin{proof}[Proof of Proposition~\ref{thm:general-derivative-closure}]
Lemma~\ref{lem:gaussian-profile-compactness} gives the representation.
Dividing $\widehat v$ by $\widehat G$ and transforming back yields
point-mass derivatives at distinct sites. Their independence gives uniqueness.

To count centers, take ordinary Gaussian sums $v_n\to v$ in $H$. Since
$\widehat G$ is bounded away from zero on compact sets,
\[
 U_n(\xi)=\frac{\widehat v_n(\xi)}{\widehat G(\xi)}
 \longrightarrow U(\xi)=\sum_q e^{-ib_q\cdot\xi}p_q(i\xi)
 \qquad\text{in }L^2_{\rm loc}.
\]
On the product of two unit balls, each of the at most $P$ exponentials in
$U_n(\xi+\eta)$ separates in $\xi$ and $\eta$, so the integral operator
has rank at most $P$. This bound passes to the limit. Indeed, the kernels
converge in $L^2$, hence the operators converge in norm.

To compute the rank of the limiting kernel, we use the Taylor expansion
\[
 U(\xi+\eta)=\sum_q\sum_{|\alpha|\le\deg p_q}
 \bigl[e^{-ib_q\cdot\xi}(\partial^\alpha p_q)(i\xi)\bigr]\,
 \frac{e^{-ib_q\cdot\eta}(i\eta)^\alpha}{\alpha!}.
\]
Independence of the $\eta$ factors makes the rank equal to the dimension
of the span of the bracketed functions. Distinct sites give independent
spans, so this dimension is $\sum_q\dim\partial^\ast p_q\le P$. For
the degree bound, differentiate $p_q$ along a direction where its top
form is nonzero. The successive derivatives have distinct degrees from
$\deg p_q$ down to zero.
\end{proof}

On the line a degree-$r$ symbol requires exactly $r+1$ centers
\cite[Theorem~3.2]{fernandez}. The forward difference $D_hw=[w(\cdot+h)-w]/h$
gives the upper bound since
\[
 p(D_h)G\in\spanop\{G(\cdot+jh):0\le j\le r\},\qquad
 p(D_h)G\longrightarrow p(\partial)G\quad\text{in }H .
\]
\begin{proposition}[Minimum center budget in the plane]\label{thm:planar-budget}
Let $b_1,\ldots,b_Q$ be distinct sites in $\R^2$ and
$p_1,\ldots,p_Q$ nonzero real polynomials. Then
\[
 \sum_{q=1}^Q p_q(\partial)G(\cdot-b_q)\in\mathcal C_P
 \quad\Longleftrightarrow\quad
 \sum_{q=1}^Q\dim\partial^\ast p_q\le P .
\]
Together with the zero function, these sums form $\mathcal C_P$.
\end{proposition}
\begin{proof}[Proof of Proposition~\ref{thm:planar-budget}]
Proposition~\ref{thm:general-derivative-closure} gives the lower bound. For the matching
upper bound, it suffices to construct $r=\dim\partial^\ast p$ translates at one site.
On $\partial^\ast p$ the derivatives $A=\partial_1$ and $B=\partial_2$
are commuting nilpotent operators, self-adjoint for the symmetric form
\[
 \mathsf H\bigl(f(\partial)p,g(\partial)p\bigr)
 =\bigl[(fg)(\partial)p\bigr](0).
\]
Pairing with all $g$ tests every derivative at zero, so the form is
nondegenerate. Wang and Jiang~\cite[Theorem~3]{wang-jiang} approximate
$(\mathsf H,\mathsf HA,\mathsf HB)$ by real triples $(H_n,S_n,T_n)$
simultaneously diagonalizable by congruence. For large $n$, $H_n$ is
invertible, so $A_n=H_n^{-1}S_n$ and $B_n=H_n^{-1}T_n$ have a common
real eigenbasis and converge to $A$ and $B$.

In the common eigenbasis, with
joint eigenvalues $\lambda_{jn}\in\R^2$ and real coefficients $w_{jn}$,
\[
 \sum_{j=1}^r w_{jn}e^{i\lambda_{jn}\cdot\xi}
 =\bigl[e^{i(\xi_1A_n+\xi_2B_n)}p\bigr](0)
 \longrightarrow \bigl[e^{i(\xi_1A+\xi_2B)}p\bigr](0)=p(i\xi),
\]
where Taylor's formula gives the last equality. Since $A_n,B_n$ stay bounded,
the matrix exponential bounds the sum by $Ce^{C|\xi|}$. Multiplying by
$\widehat G$ gives convergence in the Fourier $H^1$ norm by dominated
convergence. Each term now represents a weighted translate centered at
$-\lambda_{jn}\to0$, by nilpotence. Translate and add over the prescribed sites.
\end{proof}

In particular, six centers suffice for every planar symbol $p$ of degree
at most three, since $p,\partial_1p,\partial_2p,1,X,Y$ span a space
containing $\partial^\ast p$. For quadratic symbols,
Corollary~\ref{cor:derivative-budget} gives the minimum in every dimension.

\begin{remark}[An obstruction in higher dimensions]\label{rem:sufficiency}
For a cubic $p$ in eight variables, $\dim\partial^\ast p\le 1+8+9=18$
since all derivatives of order two and higher are affine. The sum of cubes
$\sum_{j=1}^8 x_j^3$ attains this bound, so equality holds generically.
Yet a generic $p(\partial)G$ requires at least $19$ centers.

Pair $p(\partial)G$ in $L^2$ with the $\binom{11}{3}=165$ Gaussian derivatives
of order at most three. Their Gram matrix is invertible, so these pairings give
linear coordinates for $p$. For a translate $G(\cdot-b)$, differentiating the
Gaussian overlap gives each pairing as a polynomial in $b$ times
$e^{-|b|^2/(4\sigma^2)}$. Absorbing this factor into each weight expresses the
$165$ pairings of an eighteen-center sum as polynomials in only $18(8+1)=162$
parameters. They satisfy a nonzero polynomial relation that persists on
$\mathcal C_{18}$ by continuity and cuts out a proper algebraic subset of
the polynomials of degree at most three.
\end{remark}

\subsection{Cluster splitting under a load perturbation}\label{sec:one-center-release}

\begin{theorem}[At most one center separates from each site]\label{thm:one-center-release}
Suppose the exact solution on the line for the load $f$ is
\[
 u^\ast(x)=\sum_{i=1}^s\sum_{k=0}^{m_i-1}a_{ik}G^{(k)}(x-b_i),
 \qquad b_1<\cdots<b_s,\qquad a_{i,m_i-1}\ne0 .
\]
Keep its minimum center budget $P=\sum_i m_i$. For each load direction $g$ in an
open dense subset of $H^{-1}(\R)$ and all sufficiently small
$\varepsilon>0$, the energy \eqref{eq:pb_energy} with load
$f+\varepsilon g$ has a unique fixed-budget minimizer in $\CN$.

Exactly $m_i$ centers of this minimizer, counted with multiplicity,
tend to each original site $b_i$ as $\varepsilon\downarrow0$.
The direction $g$ determines which of two alternatives holds there.
\begin{enumerate}[label={\upshape(\roman*)},leftmargin=*,itemsep=2pt]
\item All $m_i$ centers remain at one site, which may move with
      $\varepsilon$.
\item If $m_i\ge2$, one center separates from the other $m_i-1$ centers, which
      remain coincident. The separation between the two sites is of order
      $\sqrt{\varepsilon}$.
\end{enumerate}
\end{theorem}

At each multiple site $i$, the squared spread is half the sum of the
squared distances from the mean. Let $\phi_i$ be the field derivative
in this spread at the unperturbed solution after refitting all means and
coefficients. The energy Hessian gives these derivatives a positive-definite Gram matrix
$K$ in \eqref{eq:release-probes}. With $S_i=\langle g,\phi_i\rangle$,
the minimizer $r$ of $\tfrac12x^\top Kx-S^\top x$ over $x\ge0$ selects the
sites that split, namely those with $r_i>0$. At a splitting double site
the squared half-gap is $\varepsilon r_i+O(\varepsilon^{3/2})$.
See Appendix~\ref{app:one-center-release} for the proof.

\section{Adaptive projected descent through collisions}\label{sec:algorithm}
\subsection{The adaptive algorithm}\label{sec:joint-detection}
Number the $n\le P$ centers from $1$ to $n$, counting coincident centers
separately. A \emph{grouping} $\mathcal G=(B_1,\ldots,B_k)$ is an ordered
partition of these indices into blocks of sizes $r_j=|B_j|$. For $n=0$
the list is empty. Insertion appends the singleton $\{n+1\}$, and merging
replaces two blocks by their union. Centers can move, coincide or separate
within a block while the grouping stays fixed.

A singleton stores an ordinary weight and center. Larger blocks use
coordinates that remain defined when centers coincide. For block parameters
$z=(z_1,\ldots,z_k)$, the Gaussian-based approximation is
$u_z=\sum_{j=1}^k u_{z_j}$, where $u_{z_j}$ is the contribution of block
$B_j$. Its energy is $E(z)=J_\lambda(u_z)$.

\emph{Merging two centers on the line.}
Projection clips each singleton center to the interval $\mathcal B$ and
its weight to $[-\bar m,\bar m]$. For accepted centers $b_-\le b_+$ with
weights $w_-,w_+$, test a merge when pairs are allowed and $b_+-b_-\le\rho$.
Compute
\[
 \begin{gathered}
 \mu=\frac{b_-+b_+}{2},\qquad h=\frac{b_+-b_-}{2},\qquad t=(h/\sigma)^2,\\
 m_0=e^{-t/2}(w_-+w_+),\qquad m_1=e^{-t/2}\sqrt t\,(w_+-w_-).
 \end{gathered}
\]
If $t\le\bar s$ and $|m_0|,|m_1|\le\bar m$, store $(\mu,t,m_0,m_1)$,
preserving the field and the gap $2h$. A proposed value $t<0$
projects to zero, where the field is $e^{-y^2/2}(m_0+m_1y)$ with
$y=(x-\mu)/\sigma$. Positive $t$ reopens the pair to a gap $2\sigma\sqrt t$.

\emph{When to insert a center.}
At the current approximation $v=u_z$, the residual of \eqref{eq:elliptic-problem}
gives the insertion slope for a Gaussian at $b$,
\begin{equation}\label{eq:eta}
 \begin{gathered}
 r_v=-\Delta v+(1-\lambda)v+\lambda\sinh v-f\in H^{-1},\qquad
 \eta_v(b)=\langle r_v,G(\cdot-b)\rangle,\\
 J_\lambda\bigl(v+sG(\cdot-b)\bigr)=J_\lambda(v)+s\,\eta_v(b)+O(s^2).
 \end{gathered}
\end{equation}
Choosing $s$ opposite in sign to $\eta_v(b)$ lowers the energy by
$|s|\,|\eta_v(b)|$ to first order. The same residual gives the derivative
along a joint block variation $h$,
$DE(z)[h]=\bigl\langle r_{u_z},\left.\tfrac{\mathrm d}{\mathrm ds}u_{z+sh}\right|_{s=0}\bigr\rangle$.

\begin{algorithm}[htbp]
\caption{Adaptive projected descent for Gaussian-based approximation}\label{alg:joint-adaptive}
\small\raggedright
\noindent\textbf{Initialize.} Choose a merge distance $\rho>0$ and maximum
block size $\bar r$ ($\bar r\le2$ for $d\ge2$). Start with $n=\sum_j r_j\le P$
centers in blocks satisfying the size and coordinate constraints, or with an
empty list. Set the scaled step
length $R=0$, run step~3 once, then repeat steps~1--3.
\begin{enumerate}[leftmargin=2em,itemsep=3pt,topsep=3pt]
\item \textbf{Test for insertion} ($n<P$). Evaluate the slope \eqref{eq:eta}
      on a grid in $\mathcal B$. At a sampled
      maximizer $b^\ast$ of $|\eta_v|$, append the zero-weight singleton
      $(b^\ast,0)$ and increase $n$ by one if
      \[
         |\eta_v(b^\ast)|>\theta R,\qquad \theta\ge0\ \text{fixed}.
      \]
\item \textbf{Move all blocks.} Use fixed coordinate units, with Euclidean
      norms for vectors and the Frobenius norm for matrices.
      \begin{enumerate}[label=(\alph*),leftmargin=2em,nosep]
      \item After any insertion, compute $g=\nabla E(z)$ and set $\alpha=\alpha_0>0$.
      \item For each $j$, choose $z_j^+$ nearest to $z_j-\alpha g_j$
            under the block constraints in subsection~\ref{sec:stationarity}.
            Accept $z^+=(z_1^+,\ldots,z_k^+)$ if
      \begin{equation}\label{eq:joint-decrease}
         E(z)-E(z^+)\ge\frac{\gamma}{2\alpha}|z^+-z|^2,\qquad 0<\gamma<1 .
      \end{equation}
      \item On failure, shrink $\alpha$ by a fixed factor in $(0,1)$ and
            retry (b) from $z$. On acceptance, set $R\gets|z^+-z|/\alpha$,
            then $z\gets z^+$.
      \end{enumerate}
\item \textbf{Merge nearby blocks.} A pair qualifies if its union has at most
      $\bar r$ centers, diameter at most $\rho$, and admissible coordinates
      as one block. Remove a qualifying pair of smallest diameter and append
      its union as one block with the same field.
      Rescan until no pair qualifies.
\end{enumerate}
\end{algorithm}

\subsection{Block coordinates and merging}\label{sec:stationarity}
Block means lie in a fixed nonempty compact box $\mathcal B\subset\R^d$.
Scalar coefficients and dipole vectors satisfy $|m_j|,|p|\le\bar m$,
with the Euclidean norm for $p$. Write $G_{\mathrm{u}}(y)=e^{-|y|^2/2}$
and $y=(x-\mu)/\sigma$ for a block with mean $\mu$. In the formulas for a
single block, $z$ denotes that block's parameters.

\emph{Blocks on the line.} Write the centers as $\mu+\sigma d_\ell$,
so $\sum_\ell d_\ell=0$. For ordinary weights $w_\ell$, completing
the square gives
\begin{equation}\label{eq:line-block}
 u_z(x)=G_{\mathrm{u}}(y)\varphi(y),\qquad
 \varphi(y)=\sum_{\ell=1}^r w_\ell e^{d_\ell y-d_\ell^2/2}.
\end{equation}
For $r\ge2$ we require the polynomial of centered displacements to
have only real roots and impose the spread bound
\[
 \prod_{\ell=1}^r(X-d_\ell)=X^r+\sum_{j=2}^r e_jX^{r-j},
 \qquad -e_2=\tfrac12\sum_{\ell=1}^r d_\ell^2\le\bar s .
\]
The symmetric block coordinates determine
$\varphi$ even at repeated roots through its differential equation and initial data,
\[
 \begin{gathered}
 z=(\mu;\,e_2,\ldots,e_r;\,m_0,\ldots,m_{r-1}),\\
 \varphi^{(r)}+\sum_{j=2}^r e_j\varphi^{(r-j)}=0,\qquad
 \varphi^{(j)}(0)=m_j,\quad 0\le j<r .
 \end{gathered}
\]
When all centers coincide, $\varphi(y)=\sum_{j=0}^{r-1}m_jy^j/j!$, so
the field is a combination of $G,\ldots,G^{(r-1)}$ at $\mu$. For the
pair in subsection~\ref{sec:joint-detection}, $e_2=-t$ and
\[
 \varphi(y)=m_0 C(ty^2)+m_1 y S(ty^2),\qquad
 C(s)=\cosh\sqrt s,\quad S(s)=\frac{\sinh\sqrt s}{\sqrt s},\quad S(0)=1 .
\]
The second basis function tends to $y$ as $t\downarrow0$. For example, in
\eqref{eq:gaussian-first-derivative}, $m_0=0$ and $m_1$ converges
while the ordinary weights grow like $1/h$.

\emph{Pairs in several dimensions.} Centers $\mu\pm\sigma\sqrt t\,e$
with $|e|=1$ and $0\le t\le\bar s$ have label-independent coordinates
$(\mu,a,p,Q)$. Computing along the pair axis gives
\begin{equation}\label{eq:pair-block}
 \begin{gathered}
 u_z(x)=G_{\mathrm{u}}(y)\bigl[a\,C(s)+(p\cdot y)\,S(s)\bigr],\qquad s=y^\top Qy,\\
 a=m_0,\qquad p=m_1e,\qquad Q=t\,ee^\top .
 \end{gathered}
\end{equation}
For $t>0$, $p$ lies along $e$. At coincidence $Q=0$ and $p$ can point
in any direction, giving $u_z(x)=G_{\mathrm{u}}(y)(a+p\cdot y)$, or equivalently
\[
 u_z=aG(\cdot-\mu)-\sigma p\cdot(\nabla G)(\cdot-\mu).
\]

Appendix~\ref{app:block-projections} gives the nearest-point calculation
for a line triple and for a planar pair with inactive dipole bound.

\emph{Merging.} To merge two line blocks, keep all their centers and
express the sum of their fields at the joint mean. More precisely, for block sizes $r_i$,
means $\mu_i$ and profiles $\varphi_i$, this gives
\begin{equation}\label{eq:merge}
 \begin{gathered}
 \mu=\frac{r_1\mu_1+r_2\mu_2}{r_1+r_2},\qquad \Delta_i=(\mu_i-\mu)/\sigma,\\
 \varphi(y)=\sum_{i=1}^2e^{\Delta_i y-\Delta_i^2/2}\varphi_i(y-\Delta_i).
 \end{gathered}
\end{equation}
The differential equations for $\varphi_i$ give the new coefficients
$m_j=\varphi^{(j)}(0)$. Two singletons in $\R^d$ merge by \eqref{eq:pair-block}.
When several pairs qualify at the minimum diameter, the scan takes the
lexicographically first pair of block indices $(i,j)$ with $i<j$.

\FloatBarrier
\subsection{Convergence of a run}\label{sec:joint-convergence}
For a grouping $\mathcal G=(B_1,\ldots,B_k)$, let $K_{\mathcal G}$ be the
product of the parameter sets in subsection~\ref{sec:stationarity} for blocks
of sizes $|B_1|,\ldots,|B_k|$, in that order.
A direction $h$ is tangent at $z\in K_{\mathcal G}$ if
$z+s_jh_j\in K_{\mathcal G}$ for some $s_j\downarrow0$ and $h_j\to h$.
We call $z$ stationary if
\begin{equation}\label{eq:joint-stationarity}
 \langle\nabla E(z),h\rangle\ge0
 \qquad\text{for every tangent direction }h .
\end{equation}

Assume exact energy and ambient gradient evaluations and exact nearest-point
projections in the metric of step~2 of the algorithm.

\begin{theorem}[Convergence of adaptive projected descent]\label{thm:joint-stationarity}
Consider an uninterrupted run of Algorithm~\ref{alg:joint-adaptive} from any block list
allowed at initialization.
\begin{enumerate}[label={\upshape(\roman*)},leftmargin=*,itemsep=1pt,topsep=2pt]
\item The run inserts at most $P$ centers, makes at most $P-1$ merges
      and never increases the energy.
\item Let $\mathcal G$ be the final grouping. The successive parameter vectors
      $z_k$ on this grouping form a sequence of finite length and converge to a
      stationary point $z_\ast$ of $E$ on $K_{\mathcal G}$. The Gaussian-based
      approximations $u_{z_k}$ converge in $H$ to $u_{z_\ast}\in\CN$.
      The first $N$ steps on this grouping satisfy
      $\min_{0\le k<N}|z_{k+1}-z_k|/\alpha_k\le C/\sqrt N$,
      where $\alpha_k$ is the accepted step size.
\end{enumerate}
\end{theorem}

\begin{proof}
\emph{Descent at each step.} Put $d=z^+-z$. Since $z\in K_{\mathcal G}$,
projection gives $|d+\alpha\nabla E(z)|^2\le|\alpha\nabla E(z)|^2$.
Expanding the squares and applying Taylor's inequality yield
\[
 \langle\nabla E(z),d\rangle\le-\frac{|d|^2}{2\alpha},\qquad
 E(z)-E(z^+)\ge\frac{1-\alpha L}{2\alpha}|d|^2 .
\]
Here $L$ bounds the Hessian on the segment from $z$ to $z^+$. By Lemma~\ref{lem:block-maps},
each $K_{\mathcal G}$ is compact and $E$ is analytic on a neighborhood.
Since $|d|\le2\alpha|\nabla E(z)|$, one $L$ suffices for small $\alpha$
over all finitely many groupings. Choose $\delta>0$ small enough that this
bound holds for $\alpha\le\delta$ and $\delta L\le1-\gamma$. Every such step
satisfies \eqref{eq:joint-decrease}. Thus backtracking terminates, and with
shrink factor $\beta\in(0,1)$ every accepted step size is at least
$\underline\alpha=\min\{\alpha_0,\beta\delta\}>0$. Initial blocks and inserted
singletons together number at most $P$, and each merge removes one block.
Insertions and merges preserve the field and its energy.

\emph{Convergence on the final grouping.}
With $k=0$ at the first iterate in this grouping and $d_k=z_{k+1}-z_k$,
summing the accepted decreases gives
\[
 \frac{\gamma\underline\alpha}{2}
 \sum_{k=0}^{N-1}\left|\frac{d_k}{\alpha_k}\right|^2
 \le E(z_0)-E(z_N)\le E(z_0)-\min_{K_{\mathcal G}} E .
\]
The minimum is bounded by the average, giving the stated rate.
Furthermore, summability gives $d_k/\alpha_k\to0$, hence $d_k\to0$
because $\alpha_k\le\alpha_0$.

Comparing the projection with any $y\in K_{\mathcal G}$ gives the proximal normal
$n_{k+1}=-\nabla E(z_k)-d_k/\alpha_k$, which satisfies
\[
 \langle n_{k+1},y-z_{k+1}\rangle
 \le \frac{|y-z_{k+1}|^2}{2\alpha_k},\qquad y\in K_{\mathcal G}.
\]
For the constrained energy (equal to $E$ on $K_{\mathcal G}$ and
$+\infty$ elsewhere), $\nabla E(z_{k+1})+n_{k+1}$ is a subgradient
with norm at most $(L+1/\underline\alpha)|d_k|$ for large $k$.
Since $E$ is analytic and $K_{\mathcal G}$ is semialgebraic (Lemma~\ref{lem:block-maps}),
the constrained energy has a locally semianalytic graph of finite values, hence the
Kurdyka--{\L}ojasiewicz property. With the subgradient bound, sufficient
decrease and continuity on $K_{\mathcal G}$,
\cite[Theorem~2.9]{attouch-bolte-svaiter} gives finite length and convergence to $z_\ast$.

Finally, $n_{k+1}\to-\nabla E(z_\ast)$. Passing to the limit in the
normal inequality and taking $y=z_\ast+s_jh_j\in K_{\mathcal G}$ gives
\[
 \langle-\nabla E(z_\ast),h_j\rangle
 \le \frac{s_j}{2\underline\alpha}|h_j|^2,\qquad s_j>0.
\]
Letting $s_j\downarrow0$ and $h_j\to h$ proves stationarity at $z_\ast$.
By Lemma~\ref{lem:block-maps}, $z\mapsto u_z$ is continuous into $H$ and
$u_{z_\ast}\in\CN$, so $u_{z_k}\to u_{z_\ast}$ in $H$.
\end{proof}

A closed pair opens by increasing $t$ at fixed mean $\mu$ and coefficients
$a,p$. Choose the axis $e$ parallel to $p$ if $p\ne0$, or any unit
direction if $p=0$. Differentiating \eqref{eq:pair-block} at $t=0$ gives,
with $y=(x-\mu)/\sigma$,
\begin{equation}\label{eq:joint-opening}
 \left.\frac{\mathrm d}{\mathrm dt}J_\lambda(v(t))\right|_{t=0^+}
 =\left\langle r_{v(0)},\,G_{\mathrm{u}}(y)\,(e\cdot y)^2
 \left(\frac a2+\frac{p\cdot y}6\right)\right\rangle .
\end{equation}
A negative derivative lowers the energy for small admissible $t>0$.

\paragraph{Stationary pair parameters with lower-energy neighbors}
For the linear problem on the line, let $r$ be the component of $G''$
orthogonal to $G$ in $H$ and set $u^\ast=G-r$. The closed pair at
the origin with $a=1$ and $p=0$ represents $G$. Since $r$ is orthogonal
to $G$ and $G'$, the energy derivatives in $a,\mu,p$ vanish. The
opening slope in \eqref{eq:joint-opening} equals
$\sigma^2(r,G'')_H/2=\sigma^2\|r\|_H^2/2>0$, so the proposed $t<0$
projects back to zero.

Now consider $v_h=2G(\cdot-h)-G(\cdot-2h)$. Taylor expansion and $G-u^\ast=r$ give
\[
 \begin{aligned}
 v_h-G &= -h^2G''+O_H(h^3),\\
 J_0(v_h)-J_0(G)
    &= (r,v_h-G)_H+\tfrac12\|v_h-G\|_H^2
     = -h^2\|r\|_H^2+O(h^3).
 \end{aligned}
\]
Thus the pair parameters give a zero projected step even though sums of two
Gaussian translates with lower PDE energy lie arbitrarily close to $G$ in $H$.

\subsection{A residual-norm bound for the PDE error}\label{sec:state-safeguard}
The PDE residual bounds the error even at a stationary point with positive
energy gap. For every $v\in H\cap L^\infty$, including every $v\in\CN$,
the residual $r_v$ belongs to $H^{-1}$ and
\begin{equation}\label{eq:dual-residual-bound}
 \tfrac12\|v-u^\ast\|_H^2\le J_\lambda(v)-J_\lambda(u^\ast)
 \le\tfrac12\|r_v\|_{H^{-1}}^2 ,
\end{equation}
with equality throughout for the linear problem.

\begin{proof}
Since $|F'(v)|\le(\cosh\|v\|_\infty-1)|v|$, we have $F'(v)\in L^2$
and $r_v\in H^{-1}$. Expanding the quadratic term and using convexity of
$F$ gives
\[
 J_\lambda(y)\ge J_\lambda(v)+\langle r_v,y-v\rangle
                    +\tfrac12\|y-v\|_H^2,\qquad y\in H.
\]
Take $y=u^\ast$ and use
$\langle r_v,v-u^\ast\rangle\le
(\|r_v\|_{H^{-1}}^2+\|v-u^\ast\|_H^2)/2$ to obtain the upper bound.
Strong convexity at the minimizer gives the lower bound.
For $\lambda=0$, $r_v$ is the Riesz image of $v-u^\ast$ and the
energy gap is $\|v-u^\ast\|_H^2/2$.
\end{proof}

A verified upper bound $\delta$ on $\|r_v\|_{H^{-1}}$ bounds the absolute
$H^1$ error. If $\delta<\|v\|_H$, the triangle inequality also bounds the
relative error by $\delta/(\|v\|_H-\delta)$ without knowing $\|u^\ast\|_H$.

\section{Numerical experiments}\label{sec:numerics}
The code and figures for this section are available at
\url{https://github.com/danielfdzm/adaptive-gaussian-elliptic-experiments}.
We test how descent handles collisions, which clusters split under a load
perturbation, and how the choice of centers affects PDE accuracy.
We report relative $H^1$ errors $e_H(v)=\|v-u^\ast\|_H/\|u^\ast\|_H$
using exact solutions for the collision and splitting tests and independent
finite-difference references for the two prescribed loads.
Appendix~\ref{app:numerical-details} gives the settings and verification calculations.

\subsection{Solutions that require collisions}\label{subsec:joint-runs}
To examine the effect of merging, we compare Algorithm~\ref{alg:joint-adaptive}
with the same descent method run without merging. Both methods insert and
move Gaussian centers using the same rules. For targets $u^\ast$ that require diverging ordinary weights,
we define the load by \eqref{eq:elliptic-problem}. Both methods use $u^\ast$ and $\nabla u^\ast$
at quadrature nodes to evaluate the weak residual for insertion and descent.
To avoid cancellation near an exact fit, the line search computes
$J_\lambda(v)-J_\lambda(u^\ast)$ from $v-u^\ast$ and its gradient, using
the Bregman distance of $F$ for the semilinear PDE ($\lambda>0$).

On the line ($\sigma=0.65$, $\lambda=0,10$), we fit
$A\sigma G'(\cdot-b)$ with $P=2$, $A\sigma^2G''(\cdot-b)$ with $P=3$,
and one site of each kind, $5\sigma$ to $7\sigma$ apart, with $P=5$.
Each $A$ has random sign and $0.5\le|A|\le1.5$. In the plane
($\sigma=1$, $\lambda=0,1$), we fit one site $G_{\mathrm{u}}(y)(a+p\cdot y)$
with $P=2$, or three such sites at least $5\sigma$ apart with $P=6$.
At each site $a\in[-1,1]$, and $p$ has random direction and length in
$[0.5,1.5]$. We normalize coefficients and weights by the largest site
amplitude, $|A|$ on the line and $\max\{|a|,\|p\|_2\}$ in the plane.

Both methods start empty with $\theta=10$ and fixed coordinate units in
each dimension. The method with merging
uses $\rho=2\sigma$ and at most three centers per block on the line and two
in the plane. We stop if a pass makes no merge, $R\le10^{-9}$ and the updated
field calls for no insertion in step~1. The pass limit is $20000$ with merging.
Without merging, it is $5000$ on the line and $2000$ in the plane.

\begin{table}[!htbp]\centering
\caption{In each pair, the first entry is for the linear PDE ($\lambda=0$)
and the second for the semilinear PDE ($\lambda=10$ on the line and
$\lambda=1$ in the plane). ``Met tol.'' counts runs with
$e_H\le10^{-8}$ among $100$ targets ($50$ in the plane with $P=6$).
Passes are medians, with the largest count in parentheses. ``Coeff.'' and
``Weight'' give the largest magnitudes of the final block coefficients and
ordinary weights, respectively, relative to the largest target amplitude.
The error column gives the range at the pass limit for descent without merging.}
\label{tab:block-descent}
\begin{tabular}{@{}lrrrrrrr@{}}\toprule
& & \multicolumn{3}{c}{With merging} & \multicolumn{3}{c}{Without merging}\\
\cmidrule(lr){3-5}\cmidrule(l){6-8}
Domain & $P$ & Met tol. & Passes & Coeff. & Met tol. & $10^2e_H$ & Weight\\
\midrule
Line & 2 & 100, 100 & 49, 44 (153) & 1.00 & 0, 0 & 1.3--1.9 & 2.3\\
Line & 3 & 100, 100 & 227, 267 (679) & 2.00 & 0, 0 & 4.8--7.3 & 6.3\\
Line & 5 & 100, 100 & 242, 256 (659) & 2.00 & 0, 0 & 2.8--7.1 & 5.9\\
Plane & 2 & 100, 100 & 321, 358 (12114) & 1.00 & 0, 0 & 1.1--2.2 & 2.4\\
Plane & 6 & 50, 50 & 588, 688 (10163) & 1.00 & 0, 0 & 1.3--1.9 & 2.3\\
\bottomrule
\end{tabular}
\end{table}

\begin{figure}[!htbp]\centering
\includegraphics[width=\linewidth]{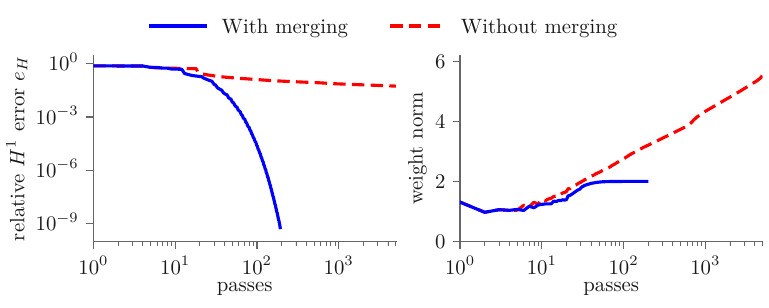}
\caption{Descent for the linear PDE ($\lambda=0$) on the line with exact
solution $u^\ast=A\sigma^2G''(\cdot-b)$ and $P=3$ centers.
Left, relative $H^1$ error over completed passes. Right, normalized maximum
block coefficient $\|m\|_\infty/|A|$ or ordinary weight $\|w\|_\infty/|A|$.}
\label{fig:block-descent}
\end{figure}

All $900$ runs with merging used their full budget, recovered the target block sizes
and met the stopping criterion with $e_H<2.5\times10^{-9}$
(Table~\ref{tab:block-descent}). At termination all means and coefficients
lay strictly inside their bounds and all spreads below their upper bound. On one planar target
with $P=6$, a center was inserted on the boundary of $\mathcal B$ and the
bound was active in early steps. In the plane with $P=2$, five runs for
each PDE needed more than $2000$ passes. With $P=6$, six runs for the
linear PDE ($\lambda=0$) and five for the semilinear PDE ($\lambda=1$)
exceeded $2000$ passes. Across the $900$ runs without merging, $e_H$ ranged from
$1.1\times10^{-2}$ to $7.3\times10^{-2}$. For descent without merging,
Figure~\ref{fig:block-descent} shows the error decreasing slowly as the largest ordinary weight grows.

\begin{figure}[!htbp]\centering
\includegraphics[width=\linewidth]{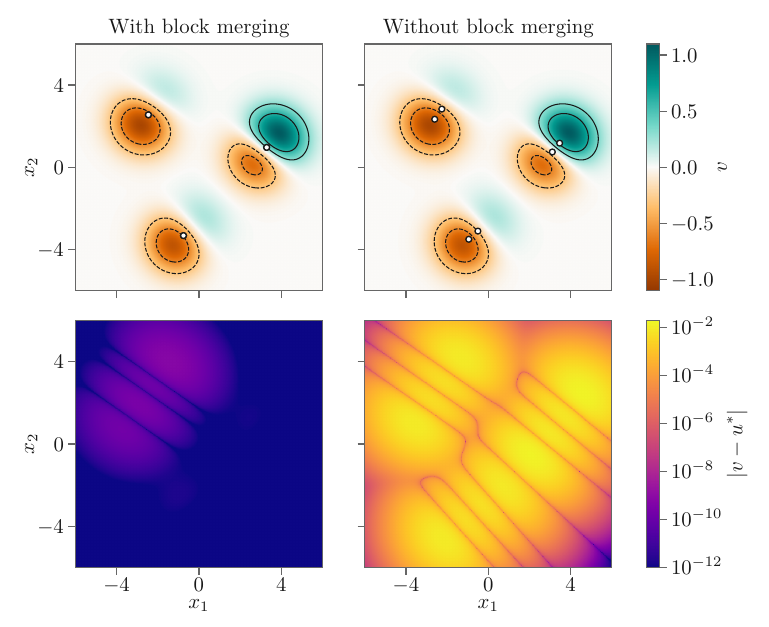}
\caption{Planar semilinear PDE ($\lambda=1$) with $P=6$ centers.
Top, fitted fields on a common scale. Circles mark the fitted centers.
Exact solution contours are solid at $0.3,0.6$ and dashed at $-0.3,-0.6$.
Bottom, pointwise absolute error on a shared logarithmic scale, with
values below $10^{-12}$ in dark violet.
With merging, the relative $H^1$ error is $4.43\times10^{-10}$ after $805$ passes.
Without merging, it is $1.76\times10^{-2}$ after $2000$ passes.}
\label{fig:planar-solutions}
\end{figure}

Figure~\ref{fig:planar-solutions} shows a three-site target whose error without
merging is near the median for the planar semilinear PDE ($\lambda=1$).
Both fits reproduce the lobes of
the exact solution, but their largest pointwise errors on the plotted
grid differ by seven orders of magnitude.

\subsection{Splitting at one and two sites}\label{subsec:split-check}
The exact solution $u^\ast=x^3G$ requires four coincident
centers at the origin. For the load perturbation of size $\varepsilon$ in
Appendix~\ref{app:four-center-fits}, the splitting law predicts that one
center separates to the right while the other three stay together. The
predicted gap is $\sqrt{8\varepsilon/3}+O(\varepsilon)$.
Of the three arrangements fitted in Table~\ref{tab:four-center-split},
the one with a single center on the right gave the smallest error at every
tested $\varepsilon$. As $\varepsilon$ decreased from $10^{-2}$ to $10^{-4}$,
the ratio of the fitted gap to $\sqrt{8\varepsilon/3}$ fell from $1.00344$ to $1.00038$.

\begin{table}[!htbp]
\centering
\caption{Local four-center fits. The gap ratio is the fitted right-hand gap
divided by $\sqrt{8\varepsilon/3}$. Errors are squared absolute $H^1$ errors
scaled by $10^3/\varepsilon^2$. Left and right locate the singleton
relative to the triple site.}
\label{tab:four-center-split}
\begin{tabular}{@{}crrrr@{}}
\toprule
$\varepsilon$ & Gap ratio & Single right & Two doubles & Single left\\
\midrule
$10^{-2}$ & 1.00344 & 7.2425 & 8.1043 & 9.0040\\
$10^{-3}$ & 1.00117 & 7.8272 & 8.1043 & 8.3851\\
$10^{-4}$ & 1.00038 & 8.0162 & 8.1043 & 8.1927\\
\bottomrule
\end{tabular}
\end{table}

Starting with no centers, Algorithm~\ref{alg:joint-adaptive} formed two
closed pairs near $-2.37$ and $2.37$, with relative $H^1$ error about $0.32$
for both the unperturbed load and the three perturbed loads. Its limit
of three centers per block excludes the exact
four-center site at $\varepsilon=0$, and the perturbed right-hand fits
require weights above the algorithm's bound of $1000$.

\begin{figure}[!htbp]\centering
\includegraphics[width=\linewidth]{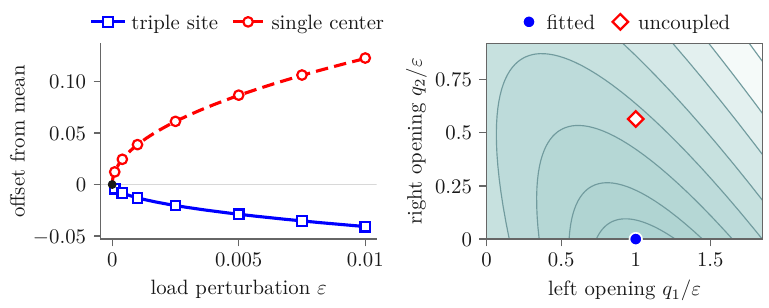}
\caption{Local splitting fits. Left, fitted positions relative to the four-center
mean. The curves place the triple at $-\delta/4$ and the singleton at
$3\delta/4$ for the predicted gap $\delta=\sqrt{8\varepsilon/3}$. Right,
contours of the leading-order energy as the two gaps vary. The filled
circle marks the fit at $\varepsilon=10^{-4}$. The open diamond shows the
prediction obtained by treating the pairs independently.}
\label{fig:site-splitting}
\end{figure}

For two pairs at $-0.8$ and $0.8$, the splitting law predicts that only
the left pair opens. Let $q_1$ and $q_2$ be the squared half-gaps of the
left and right pairs. We fitted both means and gaps, starting with both
pairs open. The right pair closed in both fits. On the left,
$q_1/\varepsilon$ was $0.99863$ at $\varepsilon=10^{-3}$ and $0.99986$
at $\varepsilon=10^{-4}$, close to the predicted value of $1$
(Figure~\ref{fig:site-splitting}). When descent started with no centers,
both pairs were still open at the $20\,000$-pass limit.

Finally, we started descent from two closed pairs at $-2$ and $2$, using
only the perturbed load. In all three runs, both pairs opened on the
first accepted step. The right pair closed on step~18 and stayed closed.
The left pair stayed open, with a final gap close to the predicted
$2\sqrt{\varepsilon}$ (Table~\ref{tab:pair-recovery}).

\begin{table}[!htbp]\centering
\caption{Load-only projected descent from the two closed pairs at $-2$ and $2$.
Spreads and relative $H^1$ errors are given at termination. The final
column is the whole-line energy derivative for opening the right pair,
divided by $\varepsilon$. A positive value means that opening the pair
increases the energy to first order.}
\label{tab:pair-recovery}
\begin{tabular}{@{}crrrrr@{}}\toprule
$\varepsilon$ & Passes & $q_1/\varepsilon$ & $q_2/\varepsilon$ & $e_H$
 & $\partial_{q_2}E_\varepsilon/\varepsilon$\\
\midrule
$10^{-2}$ & 146 & 0.999606 & 0 & $4.0625\times10^{-4}$ & 0.022380\\
$10^{-3}$ & 130 & 0.999961 & 0 & $4.0452\times10^{-5}$ & 0.022330\\
$10^{-4}$ & 110 & 0.999993 & 0 & $4.0435\times10^{-6}$ & 0.022324\\
\bottomrule
\end{tabular}
\end{table}

\subsection{PDE error and the choice of centers}\label{subsec:limits}
\emph{Starting with all three centers.} For the $P=3$ targets on the line we initialized three
zero-weight singletons at random in $[-1.5,1.5]$, disabled insertion and
applied the initial merge scan. Of $100$ runs for each PDE, $47$ reached
$e_H\le10^{-8}$ for the linear PDE ($\lambda=0$) and $48$ for the
semilinear PDE ($\lambda>0$). Thirteen were still moving
after $20000$ passes with $0.49\le e_H\le0.50$. The remaining $92$
stopped with $0.43\le e_H\le0.90$ when the required decrease
\eqref{eq:joint-decrease} fell below rounding precision and backtracking
returned a zero step. At these endpoints the projected step at $\alpha_0$
had length below $10^{-7}\alpha_0$ in the solver's units.

Of these $92$ endpoints, $81$ were closed triples $1.2\sigma$ to
$3.0\sigma$ from the target site. The other eleven were open triples or
singletons with a closed pair. Each closed triple had a positive opening
slope and energy derivatives below $2\times10^{-7}$ in magnitude for the
mean and coefficients, consistent with \eqref{eq:joint-stationarity}.
The errors also bound the normalized residuals from below,
$\|r_v\|_{H^{-1}}/\|u^\ast\|_H\ge e_H(v)$ by \eqref{eq:dual-residual-bound}.

\emph{Interacting sites.} Reducing the $P=5$ target separation on the
line to $3\sigma$--$5\sigma$, we obtained $e_H\le10^{-8}$ in $79$ of $100$
runs for the linear PDE ($\lambda=0$) and $78$ of $100$ for the semilinear
PDE ($\lambda=10$). Every run
with separation at least $4.5\sigma$ met this tolerance. In $38$ of the $43$
runs that missed it, the scan formed a singleton and two pairs, a grouping
that cannot represent $u^\ast$.
These runs were still moving after $20000$ passes with $0.02\le e_H\le0.22$.
The other five ended with a pair and a triple, one closed $1.0\sigma$ to
$1.4\sigma$ from its target site. Their errors were $0.06$--$0.13$ and
their projected step lengths at $\alpha_0$ were below $10^{-7}\alpha_0$.

\emph{A free center.} The closed pair representing $G$ in
subsection~\ref{sec:joint-convergence} has $e_H=0.717$ at $\sigma=1$ and
a zero projected step. Starting from the same field as a singleton, descent
inserted the free center at distance $1.69$ from the origin, where
$|\eta_v|=1.52$. After about $30$ passes the final pair was closed, with
a nonzero dipole coefficient and $e_H=0.465$.

\emph{Prescribed loads.} At $\sigma=1$ and $P=16$, the two problems on
the line have data
\[
\begin{aligned}
 f_{\rm odd}(x)&=\frac{25x}{0.4^2}\exp\!\left(-\frac{x^2}{2(0.4)^2}\right),
 &\lambda&=10,\\
 f_{\rm asym}(x)&=\frac{12}{\cosh^2(2(x-0.3))}
                  -\frac{6}{\cosh^2(2(x+0.7))},
 &\lambda&=5 .
\end{aligned}
\]
The runs with and without merging start empty with the insertion and
projection rules of subsection~\ref{subsec:joint-runs}, $\bar m=1000$ and
means in $[-4,4]$. They use the load for insertion slopes, gradients and line
searches. For comparison, we fit the weights on fixed grids of $16$ equally
spaced centers in $[-L,L]$, starting L-BFGS-B from zero and allowing up
to $2500$ iterations per grid. For
each weight bound we try $L=0.5,1,1.5,2,2.5,3,3.5,4,5,6$. All methods
use $768$-point Gauss--Legendre quadrature on $[-12,12]$. We select the
grid width of lowest energy on a $1536$-point rule over the same interval.
After fitting, we estimate $e_H$ by extrapolating centered finite differences
on $[-20,20]$ with $32768$ and $65536$ intervals and integrating with
a $1200$-point rule on $[-16,16]$.

\begin{table}[!htbp]\centering
\caption{Prescribed-load fits at unit Gaussian scale. The moving methods
reach the limit of $20000$ accepted passes on both loads. Grid calls include
all ten fits for each weight bound. Appendix~\ref{app:settings} explains
how calls are counted.}
\label{tab:prescribed-loads}
\setlength{\tabcolsep}{4pt}
\begin{tabular}{@{}lrrrrrr@{}}\toprule
&\multicolumn{3}{c}{Odd load}&\multicolumn{3}{c}{Asymmetric load}\\
\cmidrule(lr){2-4}\cmidrule(l){5-7}
Method & Centers & Calls & $e_H$ & Centers & Calls & $e_H$\\
\midrule
Adaptive blocks            &  7 & 179566 & 0.4591 & 10 & 110186 & 0.1138\\
Moving centers without merging &  6 & 184861 & 0.5305 &  7 & 126803 & 0.1847\\
Grid, $|w_j|\le32$         & 16 &   3261 & 0.4102 & 16 &  11630 & 0.0949\\
Grid, $|w_j|\le512$        & 16 &  12578 & 0.3113 & 16 &  17965 & 0.0629\\
\bottomrule
\end{tabular}
\end{table}

On both loads, merging reduced the error for moving centers. Both fixed-grid
fits gave smaller errors, with the lowest at weight bound $512$ (Table~\ref{tab:prescribed-loads}).

\section{Discussion and open questions}\label{sec:conclusion}
In this work, we address the coercivity gap by grouping nearby Gaussians
into blocks that preserve their weighted sum and represent its limit
when the centers coincide.
We use the same blocks to construct an adaptive descent method that
handles collisions. Once the grouping stabilizes, the block parameters converge
to a stationary point of the energy under the constraints of that grouping.
We hope these insights will carry over to other nonlinear
models for PDEs, particularly those used in neural PDE solvers.

The splitting law assumes exact representation on the line. How do
neighboring clusters respond to a load perturbation when the original
solution has positive approximation error at the given center budget?

On the computational side, can the residual guide regrouping when descent
stalls with large PDE error or exhausts its centers in a grouping that
cannot represent the solution?
On both prescribed loads, adaptive descent reached the pass limit with
centers to spare. More broadly, the cost of reaching a prescribed PDE tolerance remains open.

\phantomsection
\section*{Acknowledgments}
Enrique Zuazua was partially supported by the Alexander von Humboldt
Professorship program, the European Union's Horizon Europe MSCA project
ModConFlex (HORIZON-MSCA-2021-DN-01, Project No.~101073558), and the
European Research Council (ERC) under the European Union's Horizon Europe
research and innovation programme (Grant Agreement No.~101096251--CoDeFeL).
He also received partial support from the DFG Transregio 154 project
\emph{Mathematical Modeling, Simulation and Optimization Using the Example
of Gas Networks}, from \emph{SURE-AI: The Norwegian Centre for Sustainable,
Risk-Averse, and Ethical AI} (Grant~357482, Research Council of Norway),
and from the Madrid Government--UAM Agreement for the Excellence of the
University Research Staff in the context of the V PRICIT.
His work was also partially supported by the Basque Government through
the consolidated research group \emph{CMRG-Computational Mathematics Research
Group} under Grant~IT1856-26, by Grant~PID2023-146872OB-I00-DyCMaMod
of MICIU (Spain), and by COST Action CA24136, \emph{Interactions between
Control Theory and Machine Learning}.
DF acknowledges funding from Schaeffler AC \& Co. KG.

\FloatBarrier
\phantomsection

\Needspace{6\baselineskip}
\appendix
\section{Proofs for attainment and center counts}\label{app:geometry}
\subsection{Energy assumptions and uniform bound}\label{app:energy-assumptions}
Since $F$ in \eqref{eq:pb_energy} is convex and nonnegative, Fatou's lemma
along almost-everywhere convergent subsequences and continuity of the load term
give (A1). For $|v|,|w|\le M$, the bound $|F'(t)|\le(\cosh M-1)|t|$
on $[-M,M]$ and Cauchy--Schwarz give
\[
 \|F(v)-F(w)\|_1
 \le (\cosh M-1)\bigl(\|v\|_2+\|w\|_2\bigr)\|v-w\|_2 .
\]
Taking $w=0$ gives finiteness, and Lemma~\ref{lem:uniform-bound} supplies a common
$M$ along every $H$-convergent sequence in $\CN$, proving (A2).

\begin{lemma}\label{lem:uniform-bound}
On $\CN$, $\|v\|_\infty\le C(d,P,\sigma)\|v\|_H$.
\end{lemma}
\begin{proof}
A sequence of unit-norm ordinary Gaussian sums with diverging suprema would
contradict the uniform convergence of its finitely many recentered groups
in Lemma~\ref{lem:gaussian-profile-compactness}.
Homogeneity and almost-everywhere subsequential convergence extend
the estimate to $\CN$.
\end{proof}

\subsection{Minimum center budgets}
\begin{corollary}[Quadratic symbols]\label{cor:derivative-budget}
For a degree-two polynomial symbol $p$ whose quadratic part has rank $r$, the
minimum center budget for $p(\partial)G$ is $r+2$ in any dimension.
In particular, the minimum center budget for $\Delta G$ is $d+2$.
\end{corollary}
\begin{proof}
For $p(\xi)=\tfrac12\xi^\top A\xi+b\cdot\xi+c$, the symbol, $r$
independent linear parts of its first derivatives, and the constant
span a space of dimension $r+2$, so
Proposition~\ref{thm:general-derivative-closure} gives the lower bound.

For a matching stencil, let $u_i$ be orthonormal eigenvectors for the
nonzero eigenvalues $\mu_i$ of $A$. We use
\begin{align*}
 & A=\sum_{i=1}^r \mu_i u_i u_i^\top,\qquad
 w=\sum_{i=1}^r \mu_i u_i,\qquad
 y_h=-h^2w-h^3b .
\shortintertext{Taylor expansion in $H$ gives}
 &\begin{aligned}
  h^{-2}\sum_{i=1}^r\mu_i\bigl(G(\cdot-hu_i)-G\bigr)
   &=-h^{-1}w\cdot\nabla G+\tfrac12\nabla\cdot(A\nabla G)+O_H(h),\\
  h^{-3}\bigl(G(\cdot-y_h)-G\bigr)
   &=h^{-1}w\cdot\nabla G+b\cdot\nabla G+O_H(h).
 \end{aligned}
\end{align*}
Adding both expressions and $cG$ gives the required limit using only the
$r+2$ centers $0,hu_1,\ldots,hu_r,y_h$.
\end{proof}

\section{Cluster splitting under a load perturbation}\label{app:one-center-release}
\subsection{Which clusters split}\label{app:which-clusters-open}
For the load $f+\varepsilon g$, Theorem~\ref{thm:completed-attainment} gives a
fixed-budget minimizer. Strong convexity gives
$\|v-u^\ast\|_H\le2\varepsilon\|g\|_{H^{-1}}$ for every competitor
whose perturbed energy is at most that of $u^\ast$.

Set $s_n=v(n)/G(n)$. At $u^\ast$, these samples are sums of
$e^{nb_i/\sigma^2}$ times polynomials of degree $m_i-1$, so their minimal
recurrence has characteristic polynomial $\prod_i(X-e^{b_i/\sigma^2})^{m_i}$
of degree $P$. The Hankel matrix $(s_{k+l})_{k,l=0}^{P-1}$ is invertible,
since a null vector would give a shorter recurrence whose residual vanishes at
the first $P$ indices and hence everywhere by the order-$P$ recurrence.
Point evaluation is continuous in $H^1(\R)$, so the matrix remains
invertible near $u^\ast$. For nearby $v\in\CN$, Proposition~\ref{thm:general-derivative-closure}
bounds the recurrence order by $P$ and invertibility forces equality.
Its coefficients depend continuously on the first $2P$ samples, so root
continuity places $m_i$ centers, counted with multiplicity, near each $b_i$.

For the $m_i$ centers near $b_i$, let $\mu_i$ be their mean, $d_{i\ell}$
their displacements from $\mu_i$, and $c_{ij}=\sum_\ell d_{i\ell}^j/j$
their centered power sums, $2\le j\le m_i$.
With $z=\mathrm i\xi$, the Fourier representation takes the form
\[
 \frac{\widehat v(\xi)}{\widehat G(\xi)}
   =\sum_i e^{-\mu_i z}Y_i(z),\qquad
 \prod_\ell (D_z+d_{i\ell})Y_i=0 .
\]
The initial derivatives of each $Y_i$ of orders $0,\ldots,m_i-1$ are free.
Newton's identities express the ODE coefficients as polynomials in $c_{ij}$.
Gaussian decay dominates the $Ce^{C|\xi|}$ bound on the companion matrix
exponential, giving analytic dependence in $H$ on the initial data, means
and unrestricted $c_{ij}$. The potential series is analytic since
$\int |v|^n\le\|v\|_\infty^{n-2}\|v\|_2^2$ and $H^1(\R)\subset L^\infty$.
As the initial-data columns converge to independent Gaussian derivatives,
their Gram system gives convergence of the initial data to those of $u^\ast$.

At $u^\ast$, $Y_i=p_i(z)=\sum_k a_{ik}z^k$. Differentiating the ODE gives
$D^{m_i}\partial_{c_{ij}}Y_i=(-1)^jD^{m_i-j}p_i$ with zero initial data.
The leading term of $\partial_{c_{ij}}Y_i$, with $a_i=a_{i,m_i-1}$, is
\begin{equation}\label{eq:release-jet}
 (-1)^ja_i\frac{(m_i-1)!}{(m_i-1+j)!}z^{m_i-1+j}.
\end{equation}
At site $i$, the columns for the initial data, mean and power sums have
distinct leading degrees $0,\ldots,2m_i-1$. Independence across sites gives an
injective derivative, hence $O(\varepsilon)$ coordinate displacements.

Write $G_b^{(k)}=G^{(k)}(\cdot-b)$. The Hessian inner product and
the span of the mean and initial-data columns are
\[
 \begin{aligned}
  (v,w)_0 &= (v,w)_H+\lambda\int_{\R}(\cosh u^\ast-1)vw\,dx,\\
  W &= \spanop\bigl\{G_{b_i}^{(k)}:0\le k\le m_i,\ 1\le i\le s\bigr\}.
 \end{aligned}
\]
Let $\Pi_U$ denote orthogonal projection onto $U$ in this inner product.
Since $u^\ast$ minimizes the PDE energy over $H$, the Hessian in these
variables is their positive-definite Gram matrix. The implicit function
theorem gives a unique analytic minimizing refit with reduced energy
$\mathcal E(c,\varepsilon)$. By localization, $\mathcal E(0,\varepsilon)$
is the minimum with one movable site per cluster.
Let $v_{ij}=(I-\Pi_W)\partial_{c_{ij}}v$ at the unperturbed parameters.
Differentiating the refit equations at zero gives
\[
 \mathcal E_{c_{ij}c_{kl}}=(v_{ij},v_{kl})_0,\qquad
 \mathcal E_{c_{ij}\varepsilon}=-\langle g,v_{ij}\rangle .
\]

At a multiple site, $q_i=c_{i2}=-\sigma^2e_2$ is the squared spread.
For a pair it is the squared half-gap, with $t=q_i/\sigma^2$ in
subsection~\ref{sec:stationarity}. By \eqref{eq:release-jet}, the
refitted derivatives in $q_i$ at zero, their Gram matrix and their
pairings with the load direction are
\begin{equation}\label{eq:release-probes}
 \phi_i=v_{i2}=\frac{a_i(I-\Pi_W)G_{b_i}^{(m_i+1)}}{m_i(m_i+1)},\qquad
 K_{ij}=(\phi_i,\phi_j)_0,\quad S_i=\langle g,\phi_i\rangle .
\end{equation}
Each $\phi_i$ adds a derivative of order $m_i+1$ at a different site, so
$K$ is positive definite. Set
\begin{equation}\label{eq:release-program}
 r=\argmin_{x\ge0}
       \bigl(\tfrac12x^\top Kx-S^\top x\bigr),\qquad A=\{i:r_i>0\}.
\end{equation}

Write $d_{i\ell}=\sqrt{q_i}\,y_{i\ell}$ with $\sum_\ell y_{i\ell}=0$
and $\sum_\ell y_{i\ell}^2=2$. At $q_i=0$ choose any such shape and take
right derivatives. At fixed shape, $c_{ij}=q_i^{j/2}\sum_\ell y_{i\ell}^j/j$.
For $q=O(\varepsilon)$, $\mathcal E_{c_{ij}}=O(\varepsilon)$, so the
terms with $j\ge3$ contribute $O(\varepsilon^{3/2})$ uniformly in $y$, giving
\begin{equation}\label{eq:release-radial}
 \nabla_q\mathcal E|_y=Kq-\varepsilon S+O(\varepsilon^{3/2}).
\end{equation}
The minimizing conditions for the perturbed energy and for
\eqref{eq:release-program}, respectively, give
\[
 \begin{aligned}
  \nabla_q\mathcal E|_y\cdot(\varepsilon r-q) &\ge 0,\\
  (\varepsilon Kr-\varepsilon S)\cdot(q-\varepsilon r) &\ge 0 .
 \end{aligned}
\]
Adding the inequalities and using \eqref{eq:release-radial} and the positive
definiteness of $K$ gives $q=\varepsilon r+O(\varepsilon^{3/2})$.
Under strict complementarity, $(Kr-S)_i>0$ off $A$, so
\eqref{eq:release-radial} forces $q_i=0$ there. Exactly the sites in $A$ split.

\subsection{Size and shape of a split}\label{app:split-shape}
For $i\in A$, $m_i\ge3$, put
\begin{equation}\label{eq:release-side}
 W_A=W+\spanop\{\phi_j:j\in A\},\qquad
 T_i=-\frac{a_i\langle g,(I-\Pi_{W_A})G_{b_i}^{(m_i+2)}\rangle}{m_i(m_i+1)(m_i+2)} .
\end{equation}
By $(Kr)_A=S_A$ and \eqref{eq:release-jet}, projecting the cubic column
off $W_A$ gives $\mathcal E_{c_{i3}}=-\varepsilon T_i+O(\varepsilon^{3/2})$.
At fixed mean, stationarity gives the same value of $B_i$ at every
displacement, where
\[
 B_i(t)=\sum_{j=2}^{m_i}\mathcal E_{c_{ij}}t^{j-1},\qquad
 B_i''(t)=-2\varepsilon T_i+O(\varepsilon^{3/2})
 \quad (|t|\le\sqrt{2q_i}).
\]
For $T_i\ne0$, strict convexity or concavity allows at most two distinct
displacements, and $q_i>0$ requires two. Moving two copies of a repeated
displacement $d$ in opposite directions gives zero first variation in each
centered power sum, so the second variation of the energy is $2B_i'(d)\ge0$.
The site with negative slope is thus a singleton, on the right for $T_i>0$
and on the left for $T_i<0$. A splitting pair gives two simple sites.
If the other $m_i-1$ centers have displacement $d$, the singleton has
displacement $-(m_i-1)d$ by centering. Hence $2q_i=m_i(m_i-1)d^2$ and
\[
 \text{gap}=m_i|d|
 =\sqrt{\frac{2m_iq_i}{m_i-1}}
 =\sqrt{\frac{2m_ir_i}{m_i-1}}\,\sqrt\varepsilon+O(\varepsilon).
\]
With the active shapes fixed up to permutation, the Hessian in the active
squared spreads on $\varepsilon r_i/2\le q_i\le2\varepsilon r_i$ is
$K_{AA}+O(\sqrt\varepsilon)$. Indeed, higher centered power sums have first derivatives
$O(\sqrt\varepsilon)$ and second derivatives $O(\varepsilon^{-1/2})$
multiplied by $\mathcal E_{c_{ij}}=O(\varepsilon)$. Strict convexity gives
uniqueness for nonempty $A$, and the refit is unique for empty $A$.
An ordinary Gaussian sum attains the minimum precisely when all $m_i\le2$
and every double site splits.

Independence of the $\phi_i$ makes $g\mapsto S$ onto. Any $A$ is realized
on an open cone by taking $r$ positive on $A$ and zero elsewhere, with
$S_A=(Kr)_A$ and $S_i<(Kr)_i$ off $A$. Since
$r_A=K_{AA}^{-1}S_A$, equality at an inactive index imposes a
hyperplane condition on $S$. On each cone the derivatives
$(I-\Pi_{W_A})G_{b_i}^{(m_i+2)}$ at the splitting sites with $m_i\ge3$
are independent modulo $W$ and the opening directions, so the signs of
the $T_i$ can be prescribed independently. Failure of strict complementarity
or vanishing of a required $T_i$ thus occurs only on a finite union of
proper closed hyperplanes. Its complement is open and dense, proving
Theorem~\ref{thm:one-center-release}.

For one site with $m_1\ge3$ and $S=S_1>0$, write $K=K_{11}$ and $T=T_1$.
Let $E_y$ be the minimum energy at fixed shape $y$. By \eqref{eq:release-radial},
replacing the optimal squared spread with $q_0=\varepsilon S/K$ costs $O(\varepsilon^3)$.
The only shape-dependent term through order $\varepsilon^{5/2}$ is
$-\varepsilon T c_{13}$, so $c_{13}=q^{3/2}\sum_\ell y_\ell^3/3$ gives
\begin{equation}\label{eq:release-shape}
 \mathcal E(0,\varepsilon)-E_y=\frac{\varepsilon^2 S^2}{2K}
 +\frac{\varepsilon Tq_0^{3/2}}{3}\sum_\ell y_\ell^3
 +O(\varepsilon^3).
\end{equation}

\section{Block coordinates and projections}\label{app:descent}
\subsection{Block maps and merging}\label{app:block-analyticity}
\begin{lemma}\label{lem:block-maps}
For each grouping $\mathcal G$, $K_{\mathcal G}$ is compact and
semialgebraic, and $u_z\in\CN$ for $z\in K_{\mathcal G}$.
The maps $z\mapsto u_z\in H$ and $z\mapsto E(z)\in\R$ are real analytic
in the block coordinates. Merging by \eqref{eq:merge} preserves $u_z$.
\end{lemma}
\begin{proof}
The line block coefficients $(e_2,\ldots,e_r)$ are the polynomial image of
\[
 \left\{d\in\R^r:\ \sum_\ell d_\ell=0,\quad
                       \sum_\ell d_\ell^2\le 2\bar s\right\}.
\]
For a pair in several dimensions, $(p,Q)$ ranges over the image of the map
\[
 (c,t,e)\longmapsto (ce,t\,ee^\top),\qquad
 |c|\le\bar m,\quad 0\le t\le\bar s,\quad |e|=1 .
\]
Both images are compact and semialgebraic,
as are their products with the remaining parameter boxes.

For a line block, let $C_e$ be the companion matrix of its polynomial. The vector
\[
 (\varphi,\ldots,\varphi^{(r-1)})(y)=\exp(yC_e)m
\]
is entire in $(y,e,m)$
and bounded by $|m|\exp(|y|\,\|C_e\|)$. For pairs, the entire functions
in \eqref{eq:pair-block} satisfy $|C(s)|,|S(s)|\le e^{\sqrt{|s|}}$.
In both cases $u_z$ and $\nabla_x u_z$ extend holomorphically near each real
parameter vector with a common majorant $C\exp(-|x|^2/(4\sigma^2))$.
This gives analyticity into $H$, and $|F(t)|\le |t|^2\cosh|t|$ for complex
$t$ gives analyticity of $\int F(u_z)\,dx$ and hence of $E$.

For distinct centers, \eqref{eq:line-block} and \eqref{eq:pair-block}
are sums of translates. Approximating repeated roots by distinct real roots
on the line, or taking $t\downarrow0$ for a closed pair, gives $u_z\in\CN$
by continuity and summation over the blocks.

The merge formula \eqref{eq:merge} follows from the identity
\[
 G_{\mathrm{u}}(y-\Delta_i)=G_{\mathrm{u}}(y)e^{\Delta_i y-\Delta_i^2/2}.
\]
Multiplication by $e^{\Delta_i y}$ shifts the
characteristic roots by $\Delta_i$ to the displacements from the joint mean.
\end{proof}

\subsection{Block projections}\label{app:block-projections}
For a line pair, clip the mean, coefficients and spread to their intervals.
For three centers on the line, project $(e_2,e_3)$ onto the region
\[
 4e_2^3+27e_3^2\le 0,\qquad -e_2\le\bar s .
\]
For an exterior point, compare the nearest point
on the segment $-e_2=\bar s$ with the candidates on the curve
$(-3s^2,2s^3)$ with roots $(s,s,-2s)$. The segment includes the endpoints
of the curve. Interior candidates have $s=0$ or satisfy a quartic in $s$.
For a planar pair with inactive bound $|p|\le\bar m$, as in all our runs,
eliminating $c$ and $e$ in $p=ce$,
$Q=t\,ee^\top$ leaves a function of $t$ on $[0,\bar s]$ whose interior
critical points solve a quartic. Compare these candidates with the two
endpoints. For four or more centers on the line, we have not implemented
the projection over the real roots.

\section{Numerical verification}\label{app:numerical-details}

\subsection{Four-center fits}\label{app:four-center-fits}
\emph{One site.} We perturb the unit-scale linear load to give the solution
$u_\varepsilon^\ast=x^3G+\varepsilon(\chi_5/20+\chi_6/120)$, where
$\chi_j$ is the $H^1$-orthogonal remainder of $x^jG$ after projection
onto $\spanop\{G,xG,\ldots,x^{j-1}G\}$.
Since $x^3G=-G'''-3G'$, \eqref{eq:release-probes} gives
$\phi_1=\chi_5/20$, $S=K$, and \eqref{eq:release-side} gives
$T=\|\chi_6/120\|_H^2>0$. The perturbation is $H$-orthogonal to $W$, so
$x^3G$ remains the unique best closed-site fit for small $\varepsilon$ by
Appendix~\ref{app:which-clusters-open}. From
$\|\chi_5/20\|_H^2=407\sqrt\pi/8320$ and $\|\chi_6/120\|_H^2=405\sqrt\pi/88576$,
the limiting squared errors in the units of Table~\ref{tab:four-center-split}
are $8.1043$ after splitting and $94.8096$ for the best closed site after
refitting its position and coefficients.

For each local fit in Table~\ref{tab:four-center-split}, we fixed the
multiplicities, initialized the gap at $\sqrt{8\varepsilon/3}$, eliminated
the linear coefficients and solved both site equations at 85 digits.
For the three error columns,
\eqref{eq:release-shape} gives $\sqrt\varepsilon$ coefficients $-8.8228,0,8.8228$.
At $\varepsilon=10^{-2},10^{-3},10^{-4}$ the right-hand fits gave
$e_H=3.22\times10^{-4},3.35\times10^{-5},3.39\times10^{-6}$ and required
singleton weights of about $1371$, $43\,443$ and $1\,376\,355$, respectively.
For descent from an empty start, we used $P=4$, maximum block size three,
$\bar m=1000$ and $\rho=2$. At $\varepsilon=0$ and the three tabulated
perturbations, descent stopped after $116$--$119$ passes with
$0.31889\le e_H\le0.31962$.

\emph{Two sites.} For both two-pair experiments in the unit-scale linear
problem let $G_i=G(\cdot-b_i)$ and
$u^\ast=0.3G_1+G_1'+0.5G_2-0.8G_2'$. With $\phi_i,K$ from
\eqref{eq:release-probes}, set $S=(K_{11},K_{21}/2)^\top$ and
$h_0=\sum_i(K^{-1}S)_i\phi_i$. The load is
$(I-\partial_x^2)(u^\ast+\varepsilon h)$, with $h=h_0+0.4G_1''-0.3G_2$
at $(-0.8,0.8)$ and $h=h_0$ at $(-2,2)$.
Since $G_1'',G_2\in W$, each perturbation gives its prescribed $S$.
Ignoring the off-diagonal entries of $K$ gives the separate predictions
$q_i/\varepsilon=S_i/K_{ii}$. In both experiments the coupled
program~\eqref{eq:release-program} gives $r=(1,0)$ with $(Kr-S)_2=K_{21}/2>0$.

At $(-0.8,0.8)$ we have $S_1/K_{11}=1$ and $S_2/K_{22}\approx0.5648$.
We initialized the squared half-gaps at $q_i=\varepsilon S_i/K_{ii}$
and used 60-digit whole-line Gaussian inner products to eliminate the four linear
coefficients before fitting both means and gaps. At $\varepsilon=10^{-3}$
and $10^{-4}$ the local fits gave $e_H=2.79\times10^{-5}$ and
$2.79\times10^{-6}$, respectively. The corresponding runs from an empty
start gave $5.76\times10^{-3}$ and $5.71\times10^{-3}$.

At $(-2,2)$ we have $S_1/K_{11}=1$ and $S_2/K_{22}\approx0.2724$.
We initialized the two closed pairs representing $u^\ast$. With
$P=4$ and $\bar r=2$, each projected step varied both means, all four
coefficients and both squared half-gaps. The solution perturbation $h_0$
is orthogonal to the mean and coefficient variations, giving initial
opening slopes $-\varepsilon S_i$. In all three runs the first accepted step
gave $q/\varepsilon=(0.51218,0.08930)$ to five decimal places. The predicted
limit of the scaled derivative in the last column of Table~\ref{tab:pair-recovery}
is $(Kr-S)_2=0.0223241$ to seven decimal places.

\subsection{Settings for the descent experiments}\label{app:settings}
We use $\alpha_0=0.5$, $\gamma=0.1$, $\bar s=4$, $\bar m=10^3$ and
halve the step size on backtracking. On the line $\mathcal B=[-4,4]$,
with coordinate units $0.5$ for block means, $4$ for $e_2$, $6$ for $e_3$
and $1$ for coefficients. In the plane $\mathcal B=[-4.5,4.5]^2$, with
units $0.5$ for centers and midpoints, $1$ for weights, $a$ and $p$, and
$4$ for $Q$. Exploratory runs on these target families fixed the units,
merge distance and insertion threshold $\theta$. The search for $b^\ast$
uses $801$ grid points on the line or $65^2$ in the plane, followed by
nested local refinement. For Table~\ref{tab:block-descent}, the Gauss--Legendre
rules use $560$ nodes on $[-9.85,9.85]$ and $96^2$ on $[-11.5,11.5]^2$.
We independently check final relative $H^1$ errors, fields, gradients,
merges and nearest points. The empty-start splitting runs use the same
manufactured-solution residual and energy gap on $560$ nodes in $[-13,13]$.
We checked all one- and two-site empty-start errors with a $1120$-point
Gauss--Legendre rule on $[-17,17]$.

For Table~\ref{tab:pair-recovery}, descent uses the load on 512 equidistant
periodic nodes in $[-16,16)$.
With $A_h$ the Fourier multiplier $1+\xi^2$ and $(\cdot,\cdot)_h$ the
trapezoidal inner product, the gradient uses $A_hv-f_\varepsilon$ and
the line search computes the decrease from $v$ to $w$ as
$(v-w,A_h((v+w)/2)-f_\varepsilon)_h$. All three runs stopped at
$R\le10^{-10}$, with a zero step in floating point for $\varepsilon=10^{-2}$.
At the endpoints, 75-digit whole-line Gaussian inner products give the errors
and all eight derivatives. In the algorithm's units, $-\nabla E_\varepsilon$
was within $3.6\times10^{-10}$ of the box normal cone. Refitting both spreads
freely reproduced $q_i/\varepsilon$ to within $3.1\times10^{-6}$.

\emph{Prescribed loads (Table~\ref{tab:prescribed-loads}).}
Call counts give only an approximate work comparison. A grid call evaluates
the energy and weight gradient together. For moving centers we count each
energy difference evaluated in the line search and each residual evaluation, excluding the insertion
search. At the first accepted step reaching the call count of the grid with
bound $512$, the block errors were $0.5301$ (odd) and $0.1576$ (asymmetric).

\end{document}